\documentclass[12pt]{amsart}

\usepackage[margin=1in]{geometry}
\usepackage{amsmath}
\usepackage{amsfonts}
\usepackage{amssymb}
\usepackage{graphicx}
\usepackage{mathrsfs}
\usepackage{color}
\usepackage[mathscr]{eucal}
\usepackage{comment}

\usepackage{tikz}
\usepackage{tikz-cd}
\usepackage[shortlabels]{enumitem}
\usepackage{hyperref,url}
\hypersetup{colorlinks,linkcolor=blue,citecolor=blue,urlcolor=blue}

\newcommand{\R}{\mathbb{R}}
\newcommand{\C}{\mathbb{C}}

\newtheorem{theorem}{Theorem}[section]
\newtheorem{lemma}[theorem]{Lemma}

\newtheorem{corollary}[theorem]{Corollary}

\theoremstyle{definition}
\newtheorem{definition}[theorem]{Definition}
\newtheorem{example}[theorem]{Example}

\theoremstyle{remark}
\newtheorem{remark}[theorem]{Remark}

\numberwithin{equation}{section}

\newcommand{\Z}{\mathbb Z}
\newcommand{\Q}{\mathbb Q}
\newcommand{\F}{\mathbb F}
\newcommand{\cA}{\mathcal A}
\newcommand{\cL}{\mathcal L}

\newcommand{\mean}[1]{\langle #1\rangle}
\DeclareMathOperator{\Ham}{Ham}
\DeclareMathOperator{\osc}{osc}

\DeclareMathOperator{\Spec}{Spec}
\DeclareMathOperator{\ord}{ord}

\DeclareMathOperator{\PSS}{PSS}
\DeclareMathOperator{\CF}{CF}
\DeclareMathOperator{\HF}{HF}
\DeclareMathOperator{\QH}{QH}

\newcommand{\GG}{\widetilde G}
\newcommand{\abs}[1]{\lvert #1\rvert}

\title{Arithmetic spectral invariants on projective space}
\date{\today}

\author{Yuhan Sun}
\address{Nanjing University,
School of Mathematics,
Nanjing, China}
\email{sun.yuhan@nju.edu.cn}

\begin{document}
\begin{abstract}
For $n\ge 2$ we construct a family of linearly independent
homogeneous Calabi quasi-morphisms on $\Ham(\C P^n)$, parameterized by an interval. The method is to deform the
Hamiltonian action filtration by the $2$-adic valuation, then interpolate between two symplectic quasi-states distinguished by Kawamoto and Shelukhin. By a superheavy fiber theorem, we extract the desired family from this interpolation.
\end{abstract}
\maketitle

\tableofcontents

\section{Introduction}

In this article, we study the geometry of the Hamiltonian diffeomorphism group of
complex projective space. Let $M=\C P^n$ with the Fubini--Study form
$\omega$ normalized so that a line has area one, and put $G=\Ham(M,\omega)$. A homogeneous quasi-morphism is a map $\mu:G\to\R$ satisfying
\[
 \mu(g^m)=m\mu(g)\quad(m\in\Z),\qquad
 D(\mu):=\sup_{g,h\in G}|\mu(gh)-\mu(g)-\mu(h)|<\infty .
\]
The number $D(\mu)$ is called the defect. Write $\phi_H^t$ for the flow of a time-dependent Hamiltonian function 
$H=H_t$ and $\mean{H_t}$ for the mean with respect to $\omega^n$.
We say that $\mu$ has the Calabi property if, with our volume
normalization,
\[
             \mu(\phi_H^1)=\int_0^1\mean{H_t}dt= \int_0^1(\int_MH_t\omega^n) dt
\]
whenever $H$ is supported in a Hamiltonian displaceable open set.

Entov and Polterovich \cite{EP} constructed one such homogeneous Calabi quasi-morphism
on $G$. Fukaya, Oh, Ohta and Ono  \cite{FOOOtoric,FOOO} constructed an uncountable linearly independent family of such quasi-morphisms on the monotone product $\C P^1\times\C P^1$ and asked whether $G$ admits a similar phenomenon.
Kawamoto and
Shelukhin \cite{KS} distinguished two such quasi-morphisms, $\mu_\C$ and
$\mu_{\F_2}$, obtained from the unit of quantum cohomology over $\C$ and $\F_2$,
respectively.
The main result here interpolates between them to extra a family of linearly
independent homogeneous Calabi quasi-morphisms on $G$.

Our construction uses Floer cohomology, adding the $p$-adic contribution of the coefficients to
the action filtration. The resulting invariant is called an
\emph{arithmetic spectral invariant}.
Let $H$ be a nondegenerate Hamiltonian on $M$. For a one-periodic
orbit $\alpha$ of $H$ with capping disk $u$, write $x=[\alpha,u]$.
The Hamiltonian action filtration in our convention is
\[
 \omega(X_{H_t},\cdot)=dH_t,\qquad
 \cA_H(x)=\int_{D^2}u^*\omega+\int_0^1 H_t(\alpha(t))\,dt .
\]
In our $M=\C P^n$ case, the Hamiltonian Floer complex $\CF^*(H;R)$ is freely generated by capped orbits over a unital commutative ring $R$. On the other hand, the Floer complex is also a module over a Novikov ring $\Lambda_R=R[Q,Q^{-1}]$. Then the action filtration illustrates how a non-Archimedean
valuation enters Floer theory. Consider
the Novikov ring $\Lambda_R$ with 
\[
 \nu_Q\Big(\sum_m c_mQ^m\Big)=\min_{c_m\ne0}m,\qquad
 \nu_Q(0)=+\infty .
\]
Choose a reference capping for each orbit and let $Q$ record
recapping by a projective line. Since a line has area one, the
level of $fx$ is $\cA_H(x)+\nu_Q(f)$ for $0\ne f\in\Lambda_R$.
The order function $\nu_Q$ is trivial on the nonzero scalars in $R$.

The starting point here is to give the scalars a nontrivial valuation. Fix a prime $p$
and work over the field $\Q_p$ of $p$-adic numbers. For $c\ne0$
write
\[
 c=\sum_{k=k_0}^{\infty}a_kp^k,\qquad
 a_k\in\{0,\ldots,p-1\},\quad a_{k_0}\ne0 .
\]
Then $\ord_p(c)=k_0$, and we set $\ord_p(0)=+\infty$.
On $\CF^*(H;\Q_p)$, a capped generator $x$ admits a level from every weight $\eta\ge0$
\begin{equation}\label{eq:weight}
 \cL_{p,\eta}(cx)=\cA_H(x)+\nu_{p,\eta}(c):=\cA_H(x)+\eta\ord_p(c)
                       \qquad(c\in\Q_p^\times).
\end{equation}
A general nonzero chain admits a unique expression as a sum of distinct basis elements. The level of such a sum is defined as the minimum over its nonzero terms. Multiplication by $p$ raises the level by $\eta$. At $\eta=0$ we recover the usual action
filtration. 

The Floer differentials and monotone continuation maps do not decrease the level $\cL_{p,\eta}$ by following reasons
\begin{itemize}
    \item They do not decrease the usual action.
    \item Their contributions to scalars are \emph{integers}, which have nonnegative orders in $\Q_p$.
    \item $\eta$ is nonnegative.
\end{itemize}
The Piunikhin--Salamon--Schwarz (PSS) isomorphism also works over integers. Therefore, the arithmetic spectral invariants are defined in the usual min-max way \cite{Vit,Sc,Oh}. More precisely, we define $s_{p,\eta}(H)$ as the upper bound of
levels of a cycle representing the unit of the quantum cohomology $\QH^*(M;\Q_p)$. In Section \ref{s:weights}, we prove it indeed has the desired properties. The following theorem relates it to the usual spectral invariants $s_\C$ and $s_{\F_p}$ over $\C$ and $\F_p$ respectively, where the scalars have trivial valuations.

\begin{theorem}\label{t:path}
For every prime $p$
and every smooth Hamiltonian $H$ on $\C P^n$, the function
$\eta\mapsto s_{p,\eta}(H)$ is continuous on $[0,\infty)$ and satisfies
\begin{equation}\label{eq:stabilize}
 s_{p,0}(H)=s_\C(H),\qquad
 s_{p,\eta}(H)=s_{\F_p}(H)
       \quad\text{for all }\eta\ge\frac{n}{n+1}.
\end{equation}
\end{theorem}

To construct a family of distinct quasi-morphisms, we follow Entov--Polterovich \cite{EP} to homogenize $s_{2,\eta}$ for $0\le\eta\le n/(n+1)$. Recall that Hofer's distance on $G$
between $g$ and $h$ is the infimum of
$\int_0^1\osc H_t\,dt$ over all $H$ with $\phi_H^1=g^{-1}h$,
where $\osc H_t=\max_M H_t-\min_M H_t$.

\begin{theorem}\label{t:main}
For every $n\ge2$, the group $\Ham(\C P^n)$ admits a family
$(\sigma_t)_{0\le t\le1}$ of homogeneous Calabi quasi-morphisms
with $\sigma_0=\mu_{\F_2}$ and $\sigma_1=\mu_\C$. The family has
the following properties.
\begin{enumerate}[label=(\arabic*)]
\item \textup{(Hofer continuity)} Each $\sigma_t$ is $1$-Lipschitz with
respect to Hofer's distance and has defect at most one.
\item \textup{(Linear independence)} For any distinct
$t_1,\ldots,t_m\in[0,1]$ there is a homomorphism
$\Psi:\R^m\to\Ham(\C P^n)$ such that
$\sigma_{t_i}(\Psi(v))=v_i$ for all $v\in\R^m$ and $1\le i\le m$.
\end{enumerate}
\end{theorem}

Every nonzero homogeneous element of
$QH^*(M;\mathbb Q_p)$ is invertible. This
allows us to follow the construction of
Entov--Polterovich~\cite{EP} to obtain homogeneous
Calabi quasi-morphisms. The linear independence part will require the main proof, where we adapt a superheavy fiber
argument of Mak--Sun--Varolgunes
\cite[Corollaries~1.8--1.10]{MSV}, using a maximum formula for
the unit before homogenization (Lemma~\ref{l:max}).

\subsection{Geometric realization}

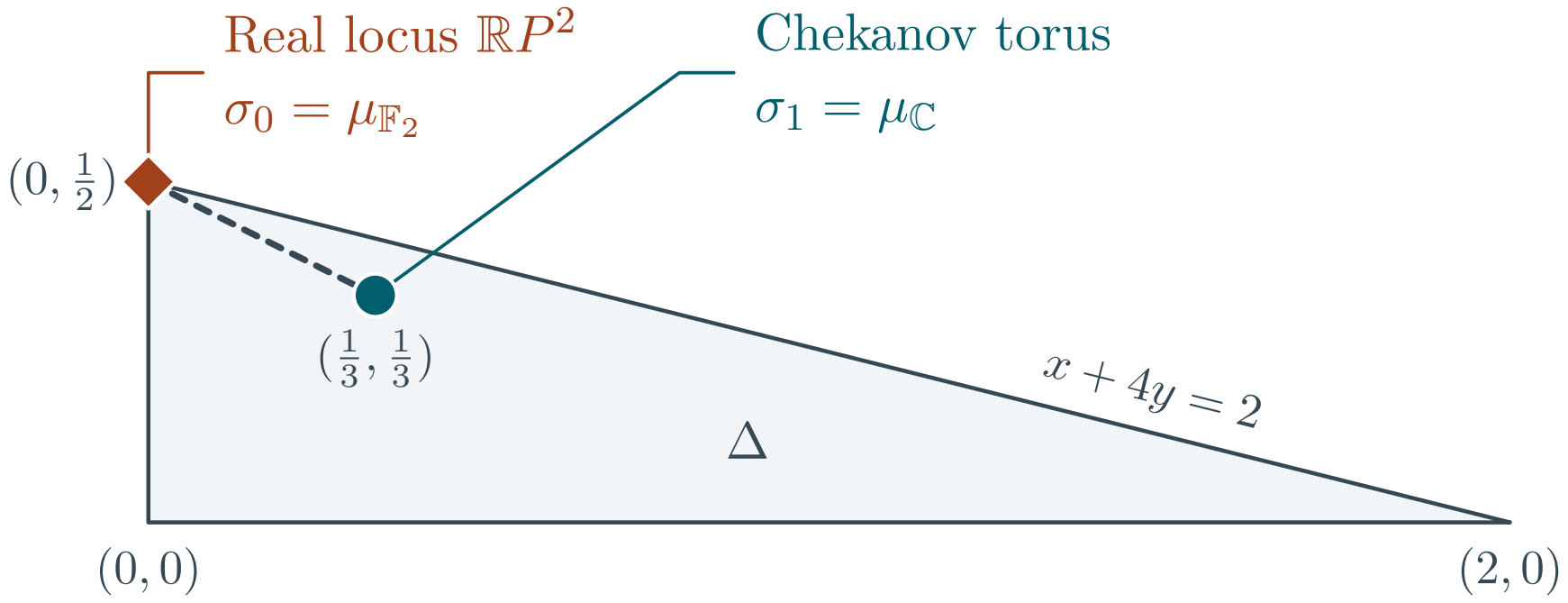
\begin{figure}
	\centering
	\definecolor{wuEdge}{RGB}{55,72,85}
	\definecolor{wuBase}{RGB}{241,245,247}
	\definecolor{wuReal}{RGB}{161,65,28}
	\definecolor{wuTorus}{RGB}{0,94,109}
	\begin{tikzpicture}[x=5cm,y=5cm,font=\small,
		line cap=round,line join=round,
		coord/.style={font=\footnotesize,text=wuEdge,inner sep=2pt},
		callout/.style={anchor=west,align=left,inner xsep=4pt,inner ysep=0pt}]
		\coordinate (O) at (0,0);
		\coordinate (E) at (2,0);
		\coordinate (R) at (0,{1/2});
		\coordinate (C) at ({1/3},{1/3});
		\draw[draw=wuEdge,fill=wuBase,line width=.85pt]
		(O) -- (R) -- (E) -- cycle;
		\path (R) -- (E) node[coord,pos=.73,sloped,above=2pt] {$x+4y=2$};
		\node[coord,below=3pt] at (O) {$(0,0)$};
		\node[coord,below=3pt] at (E) {$(2,0)$};
		\node[coord,left=4pt]  at (R) {$(0,\tfrac12)$};
		\node[coord,below=5pt] at (C) {$(\tfrac13,\tfrac13)$};
		\node[text=wuEdge] at (.88,.12) {$\Delta$};
		\draw[wuEdge,line width=1.35pt,dash pattern=on 3pt off 2.6pt] (R) -- (C);
		\draw[wuReal,line width=.7pt] (R) -- (0,.66) -- (.08,.66)
		node[callout] {Real locus $\R P^2$\\[2pt]$\sigma_0=\mu_{\F_2}$};
		\draw[wuTorus,line width=.7pt] (C) -- (.78,.66) -- (.86,.66)
		node[callout] {Chekanov torus\\[2pt]$\sigma_1=\mu_\C$};
		\node[rectangle,rotate=45,fill=wuReal,draw=white,line width=.8pt,
		minimum size=8pt,inner sep=0pt] at (R) {};
		\filldraw[fill=wuTorus,draw=white,line width=.8pt] (C) circle[radius=4.5pt];
	\end{tikzpicture}
	\caption{Toric degeneration triangle for $\C P^2$. The dashed segment joins
		the base points of the two superheavy fibers.}
	\label{fig:wu}
\end{figure}

On $\C P^2$, Kawamoto--Shelukhin distinguish $\mu_{\F_2}$ and $\mu_\C$ by showing they are supported on the disjoint $\R P^2$ and the Chekanov torus respectively. Our algebraic interpolation is actually realized through a geometric interpolation in a similar style. The picture is clearly seen from Wu's toric degeneration
\cite{Wu}. Figure~\ref{fig:wu} shows
the base of the fibration $\Phi:\C P^2\to\Delta$ in $\R^2$.
The fiber over $(0,1/2)$ is $\R P^2$, and the one over $(1/3,1/3)$
is Hamiltonian isotopic to the Chekanov torus \cite[Theorem~1.2]{OU}.
These fibers are superheavy for the quasi-states associated to
$\mu_{\F_2}$ and $\mu_\C$, respectively
\cite[Proposition~3.1.1]{KS}. Write $L_t=\Phi^{-1}(t/3,1/2-t/6)$ for $0\le t\le1$.
Then $L_0=\R P^2$, and $L_t$ is a Lagrangian torus for $0<t\le1$.

\begin{theorem}\label{t:wu-support}
For $n=2$, the family in Theorem~1.2 can be chosen so that
$\sigma_t$ is supported on $L_t$ for every $t\in[0,1]$. More
precisely, for every smooth function $F$ on $\C P^2$,
\[
 \min_{L_t} F \le \langle F\rangle-\sigma_t(\phi_F^1)
 \le \max_{L_t} F .
\]
In particular, every $L_t$ is Hamiltonian nondisplaceable.
\end{theorem}

This nondisplaceability result confirms a folklore conjecture; see \cite{Wu} and \cite[Conjecture 1.1]{TVi}. We believe there is an alternative way to solve it using Lagrangian Floer theory, in the style of \cite[Theorem 1.10]{FOOO}, however, with careful considerations on coefficients.

\begin{remark}
	There is a beautiful recent computation by Jo--Kang~\cite{JoKang}. Consider the Biran decomposition
	of $\C P^n$ associated to a smooth quadric, whose Lagrangian skeleton is $\R P^n$.
	Let $\partial U_\rho$ denote the circle bundle of a
	radius function $\rho$. For $n=2,3$, \cite[Proposition~5.3]{JoKang} computed the relative
	symplectic cohomology of $\partial U_\rho$ over the integers, where $p$-adic numbers appear naturally.

	In fact, their nonvanishing result, together with the Mayer--Vietoris
	property of relative symplectic cohomology~\cite{Var}, could provide another approach to the nondisplaceability of the tori
	$L_t$ in Theorem~\ref{t:wu-support}. Our result further establishes the
	superheaviness of each $L_t$ with respect to a corresponding
	symplectic quasi-state arising from a homogeneous Calabi
	quasi-morphism. 
\end{remark}

\begin{remark}
	Here we stick to complex projective spaces with a monotone symplectic form. With the integral package in Bai--Xu \cite[Theorem L]{BaiXu}, we expect the arithmetic spectral invariants could be defined on general closed symplectic manifolds. Then one has to turn on the Novikov coefficients. It would be very interesting to see how the interaction between two non-Archimedean valuations produces new invariants; also see Kartal \cite{Kartal} for related discussions.
\end{remark}

\subsection*{AI Methodology} 
This article is developed through extensive mathematical interactions with ChatGPT~6.3~Astra. During the conversation in another project, it proposed the idea of using the $2$-adic valuation in Floer theory. I then suggested testing this idea in Hamiltonian Floer cohomology and investigating the existence of quasi-morphisms on $\C P^2$. After many rounds of iterative experiments and refinement, it generated several results with proposed proofs. I chose to work on Theorem~\ref{t:main}, as I found both the statement and the underlying idea particularly interesting. I carefully reviewed and rewrote the manuscript, checking, expanding, and simplifying the proofs and correcting several inaccuracies. I take full responsibility for the mathematical content of this article.

\section{Arithmetic spectral invariants}\label{s:weights}

Fix a prime $p$ and a weight $\eta\ge0$. Put $N=n+1$ and let $D$
be the hyperplane class of $M=\C P^n$. For a ring $R$ and the Novikov ring $\Lambda_R=R[Q,Q^{-1}]$, we write $QH^*(M;R)$ as the quantum cohomology ring of $M$. As a group, it is
\[
H^*(M;R)\otimes_R\Lambda_R.
\]
The ring structure is determined by Gromov-Witten invariants. Concretely, with the integer grading
$|D|=2$ and $\abs{Q}=2N$, we have
\[
\begin{aligned}
\QH^*(M;R)&\cong\Lambda_R[D]/\langle D^N-Q\rangle
 \end{aligned}
\]
as a ring; see \cite[Chapter 11]{MS2}. 

Now we briefly recall the background on Hamiltonian Floer theory and spectral invariants, referring to \cite[Chapter 12]{MS2} for details. Let $H$ be a nondegenerate Hamiltonian on $M$. Two capped orbits $[\alpha_\pm,u_\pm]$ are equivalent if
\[
\alpha_-=\alpha_+, \qquad \int u_-^*\omega=\int u_+^*\omega.
\]
We define the degree of a capped orbit as 
\[
\abs{[\alpha,u]}:=\mathrm{CZ}([\alpha,u])+\frac{1}{2}\dim M.
\]
Here $\mathrm{CZ}$ means the Conley-Zehnder index of an orbit, computed with respect to the cap. Gluing a class $A\in\pi_2(M)$ changes index by
\[
\mathrm{CZ}([\alpha,u+A])= \mathrm{CZ}([\alpha,u])+ 2c_1(TM)(A).
\]
For a $C^2$-small Morse function, the degree of a critical point with a constant cap is equal to its Morse index. 

The Hamiltonian Floer complex is 
\[
\CF^*(H;R)=\bigoplus_{\abs{[\alpha,u]}=*} R\langle [\alpha, u]\rangle,
\]
where the sum is running over all capped orbits modulo equivalence in the same degree. Each capped orbit is equipped with an orientation line. Given a family of compatible almost complex structures $J_t$, one can consider the Floer equation
\begin{equation}\label{eq:Floer}
    \partial_sv+J_t(\partial_tv-X_{H_t})=0
\end{equation}
for finite-energy maps to define a Floer differential
\[
d: CF^*(H;R)\to CF^{*+1}(H;R).
\]
We use regular data and coherent integral orientations, matching
caps by $u_+\sim u_-\#v$ for both Floer and continuation cylinders.
The coefficient of $[\alpha_+,u_+]$ in $d[\alpha_-,u_-]$ is the signed count of regular index-one solutions modulo the $\R$-translation in $s$, which is an integer. For index two solutions, the compactified quotient solution space is an oriented one-manifold whose boundary consists of pairs of index-one trajectories with the gluing signs. The signed boundary count gives $d^2=0$.

For two regular end pairs $(H_{0,t},J_{0,t})$, $(H_{1,t},J_{1,t})$, choose a homotopy $(H_{s,t},J_{s,t})$ on $\R\times S^1$. Its continuation equation is
\begin{equation}\label{eq:paraFloer}
    \partial_sv+J_{s,t}(\partial_tv-X_{H_{s,t}})=0.
\end{equation}
For regular continuation data, the signed count of index-zero solutions, with no translation quotient, defines a chain map
\[
h: CF^*(H_{0,t};R)\to CF^*(H_{1,t};R).
\]
The homotopy $H_{s,t}$ is called monotone if $\partial_s H_{s,t}\geq 0$. In our sign convention, the operator $d$ does not decrease the Hamiltonian action. The same is true for $h$ if $H_{s,t}$ is monotone.

Now set $R=\Q_p$. For $c\ne0$ put $\nu_{p,\eta}(c)=\eta\ord_p(c)$ and set
$\nu_{p,\eta}(0)=+\infty$ also for $\eta=0$.
Set $\cL_{p,\eta}(0)=+\infty$. For a nonzero cochain put
\[
 \cL_{p,\eta}\Big(\sum_x c_xx\Big)
 =\min_{c_x\ne0}\{\cA_H(x)+\nu_{p,\eta}(c_x)\}.
\]
Here the sum is over pairwise distinct basis elements. Each $x$ is a capped orbit and $c_x\in\Q_p$. Recall that $\nu=\nu_{p,\eta}$ is a non-Archimedean valuation on
$\Q_p$. For any $a,b\in\Q_p$, we have
\[
\nu(ab)=\nu(a)+\nu(b),\qquad
\nu(a+b)\geq\min\{\nu(a),\nu(b)\},
\]
where the second inequality, known as the ultrametric inequality,
is an equality whenever $\nu(a)\ne\nu(b)$.
Consequently, for any Floer cochains $x,y$ and $a\in\Q_p$, we have
\[
	\cL_{p,\eta}(ax)=\nu(a)+\cL_{p,\eta}(x),\qquad
	\cL_{p,\eta}(x+y)\geq
	\min\{\cL_{p,\eta}(x),\cL_{p,\eta}(y)\},
\]
with equality in the second one whenever
$\cL_{p,\eta}(x)\ne\cL_{p,\eta}(y)$.

\begin{example}
    Let $x$ be a capped orbit of $H$. We have
    \[
    \begin{aligned}
        &\cL_{2,\eta}(x+x)=\cL_{2,\eta}(2x)=\cA_H(x)+ \eta.\\
        &\cL_{2,\eta}(x-x)=\cL_{2,\eta}(0)=+\infty.
    \end{aligned}
    \]
\end{example}

From the definition we have that

\begin{lemma}
    The Floer differentials and monotone continuation maps do not decrease the $\cL_{p,\eta}$ level.
\end{lemma}
\begin{proof}
    Let $f$ be either a Floer differential or a monotone continuation map, which is $\Q_p$-linear: 
    \[
    f(cx)=cf(x)=c\sum n_yy, \ n_y\in\Z.
    \]
The input and output actions satisfy
$\cA_{\rm out}(y)\ge\cA_{\rm in}(x)$. Hence
\[
 \cL^{\rm out}_{p,\eta}(cn_y y)
 =\cA_{\rm out}(y)+\eta\ord_p(c)+\eta\ord_p(n_y)
 \ge\cL^{\rm in}_{p,\eta}(cx).
\]
Applying the ultrametric inequality to the sum of outputs gives the needed bound.
\end{proof}

\begin{definition}\label{d:arithmetic}
Let $H$ be nondegenerate. Consider the Piunikhin--Salamon--Schwarz (PSS) isomorphism 
\[
\PSS_H: QH^*(M;\Q_p)\to \HF^*(H,\Q_p).
\]
The \emph{arithmetic spectral invariant}
of a nonzero homogeneous class $A$ is
\begin{equation}\label{eq:definition}
 s_{p,\eta}(H;A)=
 \sup\big\{\cL_{p,\eta}(z)\ \big|\
 z\in\CF^{|A|}(H;\Q_p),\ dz=0,\ [z]=\PSS_H(A)\big\}.
\end{equation}
We write
$s_{p,\eta}(H)=s_{p,\eta}(H;1)$ where $1$ is the unit of quantum cohomology.
\end{definition}

Let $H\#K$ be the concatenation running $K$ first and $H$ second, with
smooth time changes constant near the joins and the corresponding
derivative factors.
Let $\bar H_t=-H_{1-t}$ be the time reversal and let $\Spec(H)$ be the set
of actions of all capped one-periodic orbits of $H$. For $A=cD^i$
put $A^\vee=c^{-1}D^{n-i}$, so that $A*A^\vee=D^n$ is the point class.
We omit the subscripts on $s$ when $p,\eta$ are fixed.

\begin{theorem}\label{t:properties}
Let $H,K$ be nondegenerate Hamiltonians on $M$ and let $A,B$ be nonzero
homogeneous classes in $\QH^*(M;\Q_p)$.
\begin{enumerate}
\item \textup{(Finiteness and spectrality)} The number $s_{p,\eta}(H;A)$ is finite and it is attained by some cycle. In particular, $s_{p,\eta}(H;A)\in \Spec(H)+\eta\Z$.
\item \textup{(Valuation and recapping)} For $\lambda\in\Q_p^\times$,
\begin{equation}\label{eq:recap}
 s(H;\lambda A)=s(H;A)+\eta\ord_p(\lambda),\qquad
 s(H;Q*A)=s(H;A)+1 .
\end{equation}
\item \textup{(Normalization and Hamiltonian shift)} For $0\le j\le n$
and a function $r$ of time alone,
\begin{equation}\label{eq:zero}
 s(0;D^j)=0,\qquad s(H+r;A)=s(H;A)+\int_0^1 r(t)\,dt .
\end{equation}
\item \textup{(Stability)}
\begin{equation}\label{eq:stable}
 \int_0^1\min_M(H_t-K_t)\,dt
 \le s(H;A)-s(K;A)\le\int_0^1\max_M(H_t-K_t)\,dt .
\end{equation}
Therefore, we can extend the definition to all continuous functions.
\item \textup{(Homotopy invariance)} For normalized $H$, the value
$s(H;A)$ depends only on the class of its path in the universal
cover $\GG$ of $G$.
\item \textup{(Triangle inequality)}
\begin{equation}\label{eq:pants}
                s(H\#K;A*B)\ge s(H;A)+s(K;B).
\end{equation}
\item \textup{(Duality)}
\begin{equation}\label{eq:dual}
                 s(H;A)=-s(\bar H;A^\vee).
\end{equation}
In particular, it implies that $s(H)=-s(\bar H;D^n)$. 

\item \textup{(Dependence on the weight)} The function
$\eta\mapsto s_{p,\eta}(H;A)$ is continuous on $[0,\infty)$.
\end{enumerate}
\end{theorem}

\subsection{Proof of Theorem~\ref{t:properties}}
Most of the proofs are same as the usual spectral invariants; see
\cite[Chapter 12]{MS2} and
\cite[Sections~9--12]{FOOO} for details. So we will be brief here. Since we work on a monotone
symplectic manifold, we use the classical Floer theoretic
constructions with coherent integral orientations;
see \cite{Z}.
In particular, the coefficients of Floer differentials,
continuation maps and pair-of-pants products are integers.

\smallskip
\noindent\emph{Valuation and recapping.}
The scalar shift in \eqref{eq:recap} follows from the definition.
For a Floer cylinder, simultaneously recapping the input and output by a line leaves
the counts defining $d$ and PSS unchanged. Hence recapping
commutes with $d$ and takes representatives of $A$ bijectively
to those of $D^N*A$, raising the level by one.

\smallskip
\noindent\emph{Spectrality and variation of the weight.}
We follow Usher's spectrality lemma \cite{US,UZ}. Our Hamiltonian $H$ is nondegenerate; hence, it has finitely many one-periodic orbits. The degree change under recapping tells us that $\CF^*(H;\Q_p)$ is a finite dimensional vector space in each degree. Write $\ell=\cL_{p,\eta}$ and $\nu=\nu_{p,\eta}$.
In a fixed degree $|A|$
let $B$ be the space of boundaries. We construct a non-Archimedean orthogonal projection $P$,
with kernel $B$ such that $\ell(Pw)\ge\ell(w)$ for every cochain $w$; see \cite[Section 2.2]{UZ}.

If $B\ne0$, fix $v\in B\setminus\{0\}$ and choose a capped orbit
$x$ with $\ell(v)=\ell_H(v)=\cA_H(x)+\nu(v_x)$. The operation
\begin{equation}\label{eq:eli}
w\longmapsto w-(w_x/v_x)v
\end{equation}
eliminates the $x$-coordinate without lowering the level, since
$\ell((w_x/v_x)v)=\cA_H(x)+\nu(w_x)\ge\ell(w)$.
Repeat it on the coordinate hyperplane $w_x=0$ with its intersection
with $B$. The finite dimensional condition produces a composite $P$ which kills $B$, and $w-Pw\in B$ for all $w$.
Thus if $w$ represents $\PSS_H(A)$, then $z=Pw$ represents the same
class and has level at least that of every representative. Indeed, any other representative $w'$ satisfies $w'-w\in B=\ker P$, so that $Pw'=Pw=z$ and hence $\ell(z)=\ell(Pw')\geq\ell(w')$. Since
$z\ne0$, this proves finiteness and attainment.

In the above projection process, at each step fix the nonzero vector $v$ in the remaining boundary
space independently of $\eta$, once the preceding coordinates have
been chosen. For each capped orbit $x$ with $v_x\ne0$, consider the elimination operation \eqref{eq:eli},
and repeat the construction separately for each such choice of $x$,
without imposing the minimizing condition at this stage. The
dimension drops at each step, so there are only finitely many
complete composites $P_i$, including the identity if $B=0$.
For fixed $w$ as above,
\[
 s_{p,\eta}(H;A)=\max_i\cL_{p,\eta}(P_iw).
\]
Conversely, for each fixed $\eta$, we may choose at every step
a coordinate $x$ satisfying
\[
\cA_H(x)+\nu_{p,\eta}(v_x)=\cL_{p,\eta}(v).
\]
The resulting projection is among the finitely many $P_i$
constructed above and, by the preceding argument, satisfies
\[
\cL_{p,\eta}(P_iw)=s_{p,\eta}(H;A).
\]
The stability estimate below is uniform in $\eta$, so continuity also passes to degenerate $H$ by uniform approximation.

\smallskip
\noindent\emph{Stability and normalization.}
For a fixed $\eta$, the usual energy estimate carries over since continuation maps have integral contributions.

For a sufficiently small perfect Morse function the differential
vanishes and there is one generator in each degree $2j$,
$0\le j\le n$. The integral PSS image of $D^j$ has coefficient
$1$, which has $p$-adic valuation zero. Letting the function tend to zero proves~\eqref{eq:zero}.

\smallskip
\noindent\emph{Homotopy invariance.}
For nondegenerate $H$, the set $\Spec(H)$ stays
fixed in a normalized homotopy $\phi_{r,t}$ with fixed endpoint, by \cite[Lemma 9.1.9]{MS2}. Therefore, the countable set $\Spec(H)+\eta\Z$ also stays fixed. By (1) and \eqref{eq:stable} the invariant is constant along the homotopy.
For degenerate endpoints we use a common small perturbation and
pass to the limit.

\smallskip
\noindent\emph{Triangle inequality.}
It follows from the standard pair-of-pants construction. Indeed, the action estimate for each contributing solution carries over to the arithmetic filtration, since the pair-of-pants counts are integral, the valuation is additive under multiplication and satisfies the non-Archimedean triangle inequality. Applying the resulting estimate to optimal representatives and using compatibility of PSS with the quantum product gives \eqref{eq:pants}.

\smallskip
\noindent\emph{Duality.}
Finally, we prove the duality property. We explain here how the arithmetic filtration is compatible with the proof \cite{UD}. In particular, it is important to normalize the pairing,
since multiplication by a nonzero scalar may change
the level.
Fix a nondegenerate Hamiltonian $H$, consider the time reverse Hamiltonian
\[
\bar H(t,x)= -H(1-t,x).
\]
Put 
$\nu=\nu_{p,\eta}$ and write $\ell_H$ and $\ell_{\bar H}$ for
the arithmetic filtrations. Let $A=cD^i$, where $c\in \Q_p^\times$
and $i\in\mathbb Z$. Thus $k=|A|=2i$ and
$A^\vee=c^{-1}D^{n-i}$ has degree $2n-k$.

Take reverse almost complex structures $\bar J_t=J_{1-t}$.
To a capped orbit $x=[\alpha,u]$ of $H$ associate the capped orbit
\[
  \bar x=[\bar\alpha,\bar u],\qquad
  \bar\alpha(t)=\alpha(1-t),\qquad
  \bar u(\xi)=u(\bar\xi).
\]
Reversing the loop and the orientation of the capping disk gives
\[
  \mathcal A_{\bar H}(\bar x)=-\mathcal A_H(x),
  \qquad |\bar x|=2n-|x|.
\]
Choose dual generators of the orientation lines of $x$ and
$\bar x$. The pairing
\[
  \langle x,\bar y\rangle=\delta_{xy},
\]
extended $\Q_p$-bilinearly, identifies
\[
  CF^{2n-k}(\bar H;\Q_p)
  \cong\operatorname{Hom}_{\Q_p}(CF^k(H;\Q_p),\Q_p).
\]
Explicitly, $\lambda=\sum_x b_x\bar x$ is a functional acting by
\[
  \lambda\left(\sum_x a_xx\right)=\sum_x a_xb_x.
\]
A Floer cylinder $v(s,t)$ from $x$ to $y$ corresponds to another cylinder
$v(-s,1-t)$ from $\bar y$ to $\bar x$.
We refer to \cite[Sections~3.7 and~3.11.1]{Z} for a detailed discussion of sign changes.
In particular, writing
\[
  C=CF^k(H;\Q_p),\qquad
  Z=\ker d_H^k,\qquad
  B=\operatorname{im}d_H^{k-1},
\]
a functional on $C$ is a cocycle precisely when it annihilates
$B$. It induces an integral pairing which is perfect. To see this, write $C^j_\Z,Z^j_\Z,B^j_\Z$ for integral cochains, cycles and
boundaries. The sequences
\[
 0\to Z^j_\Z\to C^j_\Z\to B^{j+1}_\Z\to0,\qquad
 0\to B^j_\Z\to Z^j_\Z\to\HF^j(H;\Z)\to0
\]
split since the rightmost groups are free. Thus every
functional on cohomology extends to a cochain annihilating
boundaries, and one vanishing on cycles factors through
$B^{j+1}_\Z$ and extends to $C^{j+1}_\Z$, so is a dual boundary.
The same splittings identify cohomology after scalar extension
or reduction modulo $p$ with the corresponding change of
coefficients in integral cohomology.

We equip the reversed complex with the dual filtration:
\[
  \ell_{\bar H}(\lambda)
  =\min_{|x|=k}\{\nu(b_x)-\mathcal A_H(x)\}
  =\inf_{0\ne v\in C}
  \{\nu(\lambda(v))-\ell_H(v)\}.
\]
The second equality follows from
\[
  \nu(\lambda(v))
  \geq\ell_{\bar H}(\lambda)+\ell_H(v),
\]
and, testing on the individual generators gives the reverse
inequality for the infimum.

Let $z$ be an optimal representative of
$\operatorname{PSS}_H(A)$. Since $Z/B$ is one-dimensional,
\[
  Z=B\oplus \Q_p z.
\]
This decomposition is orthogonal: for $b\in B$ and $a\in \Q_p$,
\[
  \ell_H(b+az)
  =\min\{\ell_H(b),\nu(a)+\ell_H(z)\}.
\]
When the two levels differ this follows from the ultrametric
inequality. When they agree and $a\ne0$, a strict increase
would give
\[
  \ell_H(z+a^{-1}b)>\ell_H(z),
\]
contradicting optimality.

To extend the coordinate functional dual to $z$ from $Z$ to
$C$, apply the preceding elimination procedure to the
subspace $Z$ in place of $B$. It gives a filtration-preserving
projection $P_Z$ with kernel $Z$. Hence
$\pi=\mathrm{id}-P_Z$ is a projection onto $Z$ and
$\ell_H(\pi v)\geq\ell_H(v)$ by the ultrametric inequality.
Define $z^\vee\in CF^{2n-k}(\bar H;\Q_p)$ by
\[
  z^\vee(v)=a
  \qquad\text{if }\pi v=b+az,\quad b\in B.
\]
Then $z^\vee$ annihilates $B$ and $z^\vee(z)=1$.
Now we show
\[
  [z^\vee]=\pm\operatorname{PSS}_{\bar H}(A^\vee).
\]
We use the integral pairing above. By one-dimensionality, we may write
\[
[z^\vee]=\lambda\operatorname{PSS}_{\bar H}(A^\vee)
\]
for some $\lambda\in\mathbb Q_p^\times$.
Since the integral Floer pairing is perfect and the PSS
images of $D^i$ and $D^{n-i}$ generate the complementary
integral Floer cohomology groups, they pair to $\pm1$. The factors $c$ and $c^{-1}$ cancel upon scalar extension.
Consequently,
\[
1=z^\vee(z)
=\lambda\langle\operatorname{PSS}_H(A),
\operatorname{PSS}_{\bar H}(A^\vee)\rangle
=\pm\lambda.
\]
Thus $z^\vee$ represents
$\operatorname{PSS}_{\bar H}(A^\vee)$ up to sign.

Orthogonality gives
\[
  \nu(z^\vee(v))+\ell_H(z)
  \geq\ell_H(\pi v)\geq\ell_H(v)
\]
for any $v\neq 0$, so $\ell_{\bar H}(z^\vee)\geq-\ell_H(z)$. Conversely, every representative $\lambda$ of
$\operatorname{PSS}_{\bar H}(A^\vee)$ satisfies
$\lambda(z)=\pm1$, hence
\[
  \ell_{\bar H}(\lambda)
  \leq\nu(\lambda(z))-\ell_H(z)
  =-\ell_H(z).
\]
Thus, after changing its sign if necessary, $z^\vee$ is
optimal and
\[
  s_{p,\eta}(\bar H;A^\vee)
  =-\ell_H(z)
  =-s_{p,\eta}(H;A).
\]

\hfill$\square$

\subsection{Proof of Theorem \ref{t:path}}

For a cochain $z\in \CF^*(H;R)$. Let $\cL_0(z)$ be the minimum action on the support of $z$, with $\cL_0(0)=+\infty$. More precisely, in a pairwise distinct basis,
\[
\cL_0\left(\sum_x c_x x\right)
 =\min\{\mathcal{A}_H(x):c_x\neq0\}.
\]
For a fixed $z$ this level depends only on the support. For $R=\C$ or
$\F_p$ write $s_R(H;D^i)$ as the usual spectral invariant over $R$, with a trivial valuation. In particular, they satisfy all properties in Theorem \ref{t:properties}; see \cite[Chapter 12]{MS2}.

\begin{lemma}
    For any smooth $H$, we have $s_{p,0}(H;D^i)=s_\C(H;D^i)$.
\end{lemma}
\begin{proof}
	The usual spectral invariants are invariant under field extensions, provided that the quantum cohomology
	class is extended accordingly
	\cite[Remark~3.3.2, equation~(3.3.2)]{KS}.
	Since both $\Q_p$ and $\C$ are field extensions of $\Q$,
	the class $D^i$ is defined over $\Q$, and the valuation
	$\nu_{p,0}$ is trivial, we obtain
	\[
	s_{p,0}(H;D^i)
	=s_{\Q_p}(H;D^i)
	=s_{\Q}(H;D^i)
	=s_{\C}(H;D^i).
	\]

\end{proof}

\begin{remark}\label{rem:sign}
    Since we use different sign conventions, our $s_R(H)$ corresponds to $-c_R(-H,1)$ in \cite{KS} for $R=\C,\F_p$.
\end{remark}

Over $\F_p$, let $\beta(H)$ denote the boundary
depth of the Floer complex $\CF^*(H;\F_p)$, the least $b\ge0$ such that every homogeneous boundary $w$
has a primitive $v$ with $\cL_0(v)\ge\cL_0(w)-b$. For nondegenerate
$H$ each degree has only finitely many action values, and recapping
makes the losses periodic in degree.

\begin{lemma}\label{l:depth}
For every prime $p$ and nondegenerate $H$ we have $\beta(H)\le n/(n+1)$.
\end{lemma}
\begin{proof}
	In view of Remark~\ref{rem:sign}, the spectral norm in our
	convention is defined as
	\[
	\gamma_{\F_p}(\phi)
	=\inf_{g}\{-s_{\F_p}(g)-s_{\F_p}(g^{-1})\},
	\]
	where the infimum is taken over all lifts $g$ of $\phi$ to the
	universal cover of $G$. It is known that
	\begin{equation}\label{eq:depth}
		\beta(H)\leq\gamma_{\F_p}(\phi_H^1)
		\leq\frac{n}{n+1}.
	\end{equation}
	The first inequality is due to Kislev--Shelukhin
	\cite[Theorem~A]{KiS}. For its formulation over an arbitrary
	ground field and the fact that the boundary depth depends only
	on the time-one map, see
	\cite[p.~779 and Sections~4.3.1, 4.4.2]{Sh}.
	The second inequality follows from Kawamoto's estimate
	\cite[Theorem~2(1) and Remark~25]{Kaw}, which holds over any
	field. 
\end{proof}

Now we lift an optimal cycle from $\F_p$ to $\Q_p$ in an inductive way. The difficulty is that an integral lift need not be closed. The vanishing of odd-degree integral Floer cohomology
allows us to correct it to an integral cycle, but we have
no a priori control on the action loss of such a
correction. Instead, we inductively correct the lift
modulo higher powers of $p$, using the above boundary depth
estimate. The resulting
action loss is compensated by the increasing $p$-adic
valuation of the corrections.

\begin{proof}[Proof of Theorem~\ref{t:path}]
By stability it remains to prove \eqref{eq:stabilize} for
nondegenerate $H$ and $\eta\ge n/(n+1)$. For $i=0,n$,
let $L=s_{\F_p}(H;D^i)$. Lift the coefficients of an optimal cycle $z\in\CF^*(H;\F_p)$ to $\{0,\ldots,p-1\}$. We obtain an integral cochain in $\CF^{2i}(H;\Z)$, still written as $z$.
Since $z$ reduces to a cycle over $\F_p$, we have
\begin{equation}\label{eq:correct}
 dz=pw,\qquad \cL_0(z)\ge L,\qquad \cL_{p,\eta}(z)\ge L .
\end{equation}
Over $\Z$, the cochain $w$ is
closed by torsion-freeness, and $\cL_0(w)\ge L$ since $d$
preserves the action filtration.
Put $b=n/(n+1)$, $Z_0=z$ and $w_0=w$. We will inductively define sequences 
\[
	Z_j\in\CF^{2i}(H;\Z),\qquad
	w_j\in\CF^{2i+1}(H;\Z)
\]
such that
\[
 dZ_j=p^{j+1}w_j,\quad \cL_0(w_j)\ge L-jb,\quad
 \cL_{p,\eta}(Z_j)\ge L,\quad Z_j\equiv Z_0\pmod p .
\]
The zero-th step is done as above. Suppose the $j$-th step is done. Then $dw_j=0$ over $\Z$ hence over $\F_p$. Note that $\HF^{2i+1}(H;\F_p)=0$ and reduction can only raise the ordinary action.
By Lemma~\ref{l:depth}, we can choose a primitive of $-w_j\bmod p$
whose integral lift $v_{j+1}$ has $\cL_0(v_{j+1})\ge L-(j+1)b$. Set
\[
 Z_{j+1}=Z_j+p^{j+1}v_{j+1},\qquad
 w_{j+1}=(w_j+dv_{j+1})/p .
\]
The numerator is divisible by $p$ and division preserves support,
so $\cL_0(w_{j+1})\ge L-(j+1)b$. The correction has level
\[
 \cL_{p,\eta}(p^{j+1}v_{j+1})\ge L+(j+1)(\eta-b)\ge L .
\]
This proves the induction.

Choose $j$ so large that $L-(j+1)b$ is less than the least action of generators
in degree $2i$. Since $\HF^{2i+1}(H;\Z)=0$, take any integral
$v$ with $dv=-w_j$. Then $Z_j+p^{j+1}v$ is an integral cycle.
By integral PSS it represents $mD^i$ with $m\equiv1\bmod p$,
since the original reduction has not changed. Our choice of
$j$ gives $\cL_{p,\eta}(p^{j+1}v)\ge L$. Hence the cycle has
level at least $L$. Since $\ord_p(m)=0$, dividing by $m$ costs zero change in
$\cL_{p,\eta}$, so $s_{p,\eta}(H;D^i)\ge s_{\F_p}(H;D^i)$.
Applying duality gives
\[
 s_{\F_p}(H)\le s_{p,\eta}(H)
       =-s_{p,\eta}(\bar H;D^n)
       \le -s_{\F_p}(\bar H;D^n)=s_{\F_p}(H).
\]
\end{proof}

The functionals $s_\C$ and $s_{\F_2}$ are distinguished by
Kawamoto and Shelukhin \cite{KS} for $n\ge2$. Evaluating at a
Hamiltonian where the two differ and using continuity gives
continuum many distinct $s_{p,\eta}$. We next go to homogenization, and select a linearly independent family there.

\section{Independent quasi-morphisms}\label{s:main}

In this section, we use $s=s_{2,\eta}$ for $0\le\eta\le n/(n+1)$ to prove Theorem \ref{t:main}.

\subsection{Homogenization}

We follow the homogenization construction of Entov--Polterovich
\cite[Sections~3.3--3.6]{EP}, using the properties established in
Theorem~\ref{t:properties}. For $g\in\widetilde G$, define
\begin{equation}\label{eq:arithmetic-homogenization}
	\widetilde\mu_\eta(g)
	:=-\lim_{k\to\infty}\frac{s(g^k)}{k}.
\end{equation}
The negative sign here is a conventional choice for the Calabi property below. We first verify that $\widetilde\mu_\eta$ is a homogeneous
quasi-morphism of defect at most one. Since $D^n*D=Q$,
the triangle inequality, normalization, duality and recapping
give
\[
s(g)\le s(g;D^n)=-s(g^{-1})
\le s(g;Q)=s(g)+1.
\]
Applying the triangle inequality to $gf$ and $(gf)f^{-1}$
respectively, we obtain
\[
0\le s(gf)-s(g)-s(f)\le1.
\]
Consequently, the quasi-morphism $\widetilde{\mu}_\eta$ has defect at most one, by the following lemma; see \cite[Corollary 2.59]{Cal}.

\begin{lemma}\label{l:homogenization}
	Let $G$ be a group and $s:G\to\R$ a function satisfying
	\[
	0\le s(gf)-s(g)-s(f)\le C
	\]
	for all $g,f\in G$ and some constant $C\ge0$.
	Then the homogenization
	\[
	h(g):=\lim_{k\to\infty}\frac{s(g^k)}{k}
	\]
	is a homogeneous quasi-morphism of defect at most $C$.
	Moreover, $s(g)\le h(g)\le s(g)+C$.
\end{lemma}
\begin{proof}
	The existence of the limit follows from Fekete's lemma and
	the inequalities
	\[
	ks(g)\le s(g^k)\le ks(g)+(k-1)C.
	\]
	In particular, $s(g)\le h(g)\le s(g)+C$.
	Homogeneity for positive integers follows from the definition.
	Since
	\[
	s(e)-C\leq s(g^k)+s(g^{-k})\leq s(e),
	\]
	dividing by $k$ and taking the limit gives
	$h(g^{-1})=-h(g)$. Moreover, the hypothesis implies
	that $|s(ab)-s(ba)|\leq C$ for all $a,b\in G$.
	In particular,
	\[
	|s(fg^kf^{-1})-s(g^k)|\leq C.
	\]
	Dividing by $k$ and taking the limit gives
	$h(fgf^{-1})=h(g)$.

	Using the identity
	\[
	(gf)^k=\left(\prod_{j=1}^k g^jfg^{-j}\right)g^k
	\]
	and the inequalities
	\[
	h(f)-C\le s(g^jfg^{-j})\le h(f),
	\]
	we obtain
	\[
	s(g^k)+k(h(f)-C)
	\le s((gf)^k)
	\le s(g^k)+k(h(f)+C).
	\]
	Dividing by $k$ and taking the limit gives
	$|h(gf)-h(g)-h(f)|\le C$.
\end{proof}

The stability estimate \eqref{eq:stable} implies that
$\widetilde\mu_\eta$ is $1$-Lipschitz with respect to
Hofer's pseudo-metric on $\widetilde G$. For a smooth Hamiltonian $H$, put
\[
\zeta_\eta(H):=\lim_{k\to\infty}\frac{s(H^{\# k})}{k}.
\]
By the Hamiltonian shift property, we have
\begin{equation}\label{eq:unnormalized-homogenization}
	\widetilde\mu_\eta(H)
	=\int_0^1\mean{H_t}\,dt-\zeta_\eta(H),
\end{equation}
where the left-hand side is evaluated on the path generated
by the normalization of $H$.

The Calabi property follows from the displacement method
\cite[Proof of Theorem~14.1(2)]{FOOO}. The only difference is that, for nondegenerate $H$, our $s(H)$ takes value in $\Spec(H)+\eta\Z$. On the other hand, it is also a countable subset of $\R$, which does not contain any interval, as used for $\Spec(H)$ in the cited proof. 

Finally, restricting $\zeta_\eta$ to autonomous Hamiltonians
gives a symplectic quasi-state; see \cite[Section 3]{Entov} for its properties. Indeed, normalization, monotonicity
and Lipschitz continuity follow from
\eqref{eq:zero} and \eqref{eq:stable}. The Calabi property
gives vanishing on displaceable supports, while Hamiltonian
invariance and Poisson additivity follow from conjugation
invariance and additivity on commuting elements of a homogeneous
quasi-morphism. By continuity, $\zeta_\eta$ extends to continuous functions.

\begin{lemma}\label{l:weight-continuity}
For every smooth function $F$ on $M$, the map
\[
 [0,n/(n+1)]\longrightarrow\R,\qquad
 \eta\longmapsto\zeta_\eta(F)
\]
is continuous.
\end{lemma}
\begin{proof}
By the triangle inequality and Fekete's lemma,
\[
 \zeta_\eta(F)=\sup_{k\ge1}\frac{s_{2,\eta}(kF)}{k}.
\]
Since each term on the right-hand side is continuous in $\eta$
by Theorem \ref{t:properties}, the function $\eta\mapsto\zeta_\eta(F)$ is
lower semicontinuous. Applying the same argument to $-F$ and
using $\zeta_\eta(-F)=-\zeta_\eta(F)$ gives upper
semicontinuity.
\end{proof}

\begin{lemma}\label{l:descent}
    The quasi-morphism $\widetilde\mu_\eta$ descends from $\widetilde G$ to $G$.
\end{lemma}
\begin{proof}
Let $\pi:\widetilde G\to G$ be the projection. Its kernel consists of
Hamiltonian loops and is central in $\widetilde G$. Since
$\widetilde\mu_\eta$ is additive on Poisson commuting elements, it suffices to prove that it vanishes on every loop $\lambda\in\ker\pi$. 

Fix a normalized Hamiltonian $H$ generating a loop $\lambda$. We perturb it in the following way. Let $f$ be a normalized $C^2$-small perfect Morse function on $M$. Consider the concatenation
\[
H^\varepsilon=H\#(\varepsilon f).
\]
Since $H$ generates a loop, its time-one map is the identity. Hence $H^\varepsilon$ has exactly $N=n+1$
one-periodic orbits and is nondegenerate.

Recapping by a line raises degree by $2N$, so each geometric
orbit contributes exactly once in degrees $0,\ldots,2N-1$.
Integral PSS isomorphism gives
\[
\sum_{j=0}^{2N-1}\operatorname{rank}\CF^j(H^\varepsilon;\mathbb Z)
=N=
\sum_{j=0}^{2N-1}\operatorname{rank}\HF^j(H^\varepsilon;\mathbb Z).
\]
In each degree cohomology has dimension at most that of the
cochains, hence equality holds term by term. Thus
\[
\CF^{2i}(H^\varepsilon;\mathbb{Z})\cong\mathbb{Z}
\qquad(0\leq i\leq n),
\]
while the odd-degree groups in this range vanish. In particular, the
differential vanishes, and degree zero contains a single integral generator
$x_\varepsilon$. The integral PSS isomorphism identifies its class, up to
sign, with the unit:
\[
[x_\varepsilon]=\pm\operatorname{PSS}_{H^\varepsilon}(1).
\]
There are no boundaries in degree zero, so $\pm x_\varepsilon$ is the unique
cycle representing the unit. Its arithmetic level is therefore
\[
\cL_{2,\eta}(\pm x_\varepsilon)
 =\mathcal A_{H^\varepsilon}(x_\varepsilon)
  +\eta\,\operatorname{ord}_2(\pm1)
 =\mathcal A_{H^\varepsilon}(x_\varepsilon).
\]
The right-hand side is independent of $\eta$. The same unique-generator
computation over $\mathbb C$ gives the complex spectral invariant, and hence
\[
s_{2,\eta}(H^\varepsilon)
 =\mathcal A_{H^\varepsilon}(x_\varepsilon)
 =s_{\mathbb C}(H^\varepsilon).
\]
Letting $\varepsilon\to0$ and using stability, we obtain
\[
s_{2,\eta}(\lambda)=s_{\mathbb C}(\lambda).
\]

For every $k\geq1$, the iterate $\lambda^k$ is again a Hamiltonian loop.
Applying the same perturbation argument to a generator of
$\lambda^k$ gives
\[
s_{2,\eta}(\lambda^k)=s_{\mathbb C}(\lambda^k).
\]
Consequently,
\[
\begin{aligned}
\widetilde\mu_\eta(\lambda)
 &=-\lim_{k\to\infty}\frac{s_{2,\eta}(\lambda^k)}{k}\\
 &=-\lim_{k\to\infty}\frac{s_{\mathbb C}(\lambda^k)}{k}\\
 &=\widetilde\mu_{\mathbb C}(\lambda).
\end{aligned}
\]
The last term vanishes on loops by \cite[Theorem~1.3, Section~4.3]{EP}. Thus $\widetilde\mu_\eta(\lambda)=0$.
\end{proof}
Write $\mu_\eta$ for the descended map. At $\eta=0$ and
$\eta=n/(n+1)$, Theorem~\ref{t:path} and Remark~\ref{rem:sign}
give $\mu_\C$ and $\mu_{\F_2}$, respectively.

\subsection{A max formula}

Now we prepare to distinguish the quasi-morphisms. The proof is motivated by the techniques in \emph{relative symplectic cohomology}. Mak--Sun--Varolgunes use its Mayer--Vietoris property to find a heavy fiber of a smooth map with Poisson commuting
components. For a genuine symplectic quasi-state this fiber is
superheavy, which gives point evaluation
\cite[Corollaries~1.8--1.10]{MSV}. We adapt their argument to a
single function. First, we present a max formula for spectral invariants, whose proof is motivated by the chain level Mayer--Vietoris construction.

\begin{lemma}[Max formula]\label{l:max}
Fix a prime $p$. For every $\eta\ge0$ and every pair of smooth functions
$F_1,F_2\ge0$ on $M$ with $F_1F_2=0$, we have
\[
               s(F_1+F_2)=\max\{s(F_1),s(F_2)\}.
\]
\end{lemma}
\begin{proof}
By approximation and stability we may assume that the supports
are disjoint and each $F_i$ has zero Hessian at its critical points; see \cite[Definition~3.11 and Claim~2]{BFPS}.

If one function vanishes, the formula follows from monotonicity.
Otherwise take a $C^2$-small perfect Morse function $K$. Take $\varepsilon$ small and perturb $\varepsilon K$ slightly to $K_t$ so that $K_t$ and
\[
 H_1=K_t+F_1,\qquad H_2=K_t+F_2,\qquad H=K_t+F_1+F_2
\]
are simultaneously nondegenerate, by intersecting four open dense conditions. We assume $K_t$ has a unique one-periodic orbit of degree zero. In a fixed Riemannian metric take $\sup|X_{K_t}|$ smaller than the distance
between the supports of $F_1, F_2$. No one-periodic orbit of any of the four Hamiltonians meet both supports.

From the construction we have $K_t=\min(H_1,H_2)$ and $H=\max(H_1,H_2)$. We adapt the proof
of the Mayer--Vietoris property in \cite[Proposition~4.1.1 and Lemma~4.1.3]{Var}. Let $\mathcal P(G)$ denote the set of capped one-periodic orbits of $G$.
Since no orbit of the four Hamiltonians meets both supports, we can fix a bijection
\begin{equation}\label{eq:bijection}
    \mathcal P(H)\sqcup\mathcal P(K_t)
\cong \mathcal P(H_1)\sqcup\mathcal P(H_2).
\end{equation}
For orbits avoiding $\operatorname{supp} F_2$, we identify
the orbits of $H$ with those of $H_1$, and those of $K_t$ with
those of $H_2$. All remaining orbits necessarily avoid
$\operatorname{supp} F_1$, so we identify the orbits of $H$ with
those of $H_2$, and those of $K_t$ with those of $H_1$. The identified orbit is called a common orbit of the corresponding Hamiltonians, which agree on
an open neighborhood of the orbit by our construction. Thus the identification preserves
cappings, actions and linearized flows, and hence also degrees. Here we regard the capped orbits as labeled by their
respective Hamiltonians, so that a common capped orbit
gives rise to two distinct elements of the formal disjoint union.

For $i=1,2$ put $P=F_{3-i}$ and keep the monotone homotopy
$H_{s,t}=H_{i,t}+\chi(s)P$ fixed. Here $\chi$ is zero for $s\le-1$,
one for $s\ge1$ and strictly increasing with positive derivative
on the transition region $(-1,1)$. We will use this homotopy to construct Floer continuation maps. For a Floer cylinder $u$ and induced caps, the energy identity reads
\[
 \cA_H(y)-\cA_{H_i}(x)
 = E(u)+\int_{\R\times S^1}\chi'(s)P(u)\,ds\,dt .
\]
If the action difference is zero, then $u$ is
stationary with zero $s$-derivative and $P$ vanishes along the orbit.

Choose a single $J_t$ regular for all four ends. For each
continuation vary $J_{s,t}$ in the open transition region away
from the finitely many input orbit graphs in $S^1\times M$,
keeping $J_t$ on those graphs. Along a stationary solution the
Hessian of $P$ vanishes by our assumption. Its linearized Floer operator is invertible by
\cite[Lemma~2.4]{Salamon}. This achieves regularity for stationary cylinders.

A nonstationary solution has $\partial_su\ne0$ somewhere in
the transition region. Otherwise the same loop solves the equation for
all values of $\chi$, and unique continuation identifies $u$
with its stationary extension. Then a variation of $J_{s,t}$ at $\partial_su\ne0$ gives regularity as in
\cite[Proposition~3.1 and Theorem~5.1]{FHS}.

The resulting regular monotone homotopies give Floer continuation maps over $\Q_p$
\[
T_i:\CF^*(H_i)\to \CF^*(H).
\]
Write the sum of continuation maps as
\[
 T:\CF^*(H_1)\oplus\CF^*(H_2)\longrightarrow\CF^*(H),
 \qquad T(y_1,y_2)=T_1y_1+T_2y_2 .
\]
We first construct a right inverse of $T$, then show that a lift of a
degree-zero cycle is closed.

\smallskip
\noindent\emph{Lifting cochains.}
Restricting the bijection \eqref{eq:bijection} to $\mathcal P(H)$ gives an injection
\[
\iota:\mathcal P(H)\hookrightarrow \mathcal P(H_1)\sqcup \mathcal P(H_2).
\]
For each capped orbit $x\in \mathcal P(H)$, the corresponding
Hamiltonians that have $x$ as a common orbit agree on a neighborhood of $x$. By above regularity discussion, a
stationary cylinder from $\iota(x)$ to $x$ is regular
and contributes with coefficient $+1$ once proper orientation chosen; see \cite{Z}.
Define a degree-preserving linear map
\[
S:\CF^*(H)\longrightarrow \CF^*(H_1)\oplus \CF^*(H_2),
\qquad S(x)=\iota(x).
\]
By construction, $S$ preserves the arithmetic level.
Moreover, the energy identity implies that the stationary
cylinder is the unique contribution from $\iota(x)$
with zero action increase. Consequently,
\[
TS(x)=x+\sum_{\mathcal A_H(y)>\mathcal A_H(x)}
n_{xy}y,\qquad n_{xy}\in\mathbb Z.
\]
Thus $TS=I+U$, where $U$ has integral entries and
strictly increases action. Since the Floer complex is
finite dimensional in each degree, $U$ is nilpotent
in each degree. Therefore
\[
R:=S(I+U)^{-1}=S\sum_{j\geq0}(-U)^j
\]
is a well-defined right inverse of $T$.
Since $\nu_{p,\eta}$ is nonnegative on integers,
$R$ preserves every lower cutoff of the arithmetic
filtration.

\smallskip
\noindent\emph{Lifting cycles.}
Put $C=\ker T$, a subcomplex over $\Q_p$. We have
\begin{equation}\label{eq:count}
                    \dim C^j=\dim\CF^j(K_t)
                    \qquad(j\in\Z),
\end{equation}
by the bijection \eqref{eq:bijection}. By PSS
we have
\[
\HF^0(H_i;\Q_p)\cong \HF^0(H;\Q_p)\cong \QH^0(M;\Q_p)\cong \Q_p
\]
and they vanish in odd degrees. The long exact
sequence of
\[
0\longrightarrow C\longrightarrow
 \CF^*(H_1)\oplus\CF^*(H_2)\xrightarrow{\,T\,}\CF^*(H)
 \longrightarrow0
\]
gives
\[
                \dim H^0(C)=1=\dim C^0.
\]
In particular, every element of $C^0$
is consequently closed. For a degree-zero cycle $z$ at $H$, cohomology level surjectivity of $T$
gives a cycle $y$ with $Ty=z+dw$. Chain level surjectivity of $T$ gives a $v$ of degree $-1$
with $Tv=w$. Then $y-dv$ is a cycle lifting $z$.
Since $Rz-(y-dv)\in C^0$, we have $Rz$ is closed.

\smallskip
\noindent\emph{Normalizing the class.}
Apply this to an optimal cycle $z$ representing the unit at $H$, with lift
$Rz=(y_1,y_2)$. It is closed by above discussion. Since $\QH^0(M;\Q_p)=\Q_p\cdot1$, write
$[y_i]=c_i\,\PSS_{H_i}(1)$. Naturality between PSS and continuation maps gives $c_1+c_2=1$ since $T(Rz)=z$. Hence
\[
  0=\nu_{p,\eta}(1)\ge\min\{\nu_{p,\eta}(c_1),\nu_{p,\eta}(c_2)\}.
\]
Choose a nonzero $c_i$ attaining the minimum. Dividing by $c_i$
in $\Q_p$ gives a representative of $\PSS_{H_i}(1)$ with
\[
 \cL_{p,\eta}(y_i/c_i)=\cL_{p,\eta}(y_i)-\nu_{p,\eta}(c_i)
                    \ge \cL_{p,\eta}(z).
\]
Thus $s(H)\le\max_i s(H_i)$. Monotonicity gives the reverse
inequality. First let $K_t$ tend to zero with the approximations of $F_i$
fixed. Then remove the approximations by stability.
\end{proof}

For max formulas under other interesting geometric conditions, see \cite{HLS,GT,BT}.

\subsection{Superheavy fibers and linear independence}

Return to $M=\C P^n$, $p=2$ and $0\le\eta\le n/(n+1)$. For a smooth function $F$ we have
\[
 \zeta_\eta(F)=\mean F-\mu_\eta(\phi_F^1)
              =\lim_{k\to\infty}s_{2,\eta}(kF)/k .
\]
Following \cite{EP09} and the convention in \cite[Definition~2.8]{MSV}, a compact set $K$ is
$\zeta_\eta$-superheavy if $\zeta_\eta(F)\ge\min_K F$ for all $F$. Applying this to $-F$ also gives $\zeta_\eta(F)\le\max_K F$. For two functions $F,G$ that Poisson commute, we have $\zeta_\eta(F+G)=\zeta_\eta(F)+\zeta_\eta(G)$.

\begin{lemma}\label{l:fiber}
For a smooth $F:M\to\R$, let $t=\zeta_\eta(F)$. The fiber $F^{-1}(t)$
is $\zeta_\eta$-superheavy. In particular,
\begin{equation}\label{eq:evaluate}
                 \zeta_\eta(f(F))=f(t)
                 \qquad \forall f\in C(\R).
\end{equation}
\end{lemma}
\begin{proof}
Replacing $F$ by $F-\zeta_\eta(F)$, we may assume that
$\zeta_\eta(F)=0$. Put $F_\pm=\max\{\pm F,0\}$, we have 
\[
F_-F_+=0, \qquad F_+-F_-=F, \qquad F_++F_-=\abs{F}.
\]
By approximation, we assume $F_\pm$ have disjoint support. Hence they Poisson commute. Applying additivity to their difference gives
\[
0=\zeta_\eta(F)= \zeta_\eta(F_+-F_-)=\zeta_\eta(F_+)-\zeta_\eta(F_-),\qquad \zeta_\eta(F_+)=\zeta_\eta(F_-).
\]
On the other hand, applying Lemma~\ref{l:max} to $kF_+$ and
$kF_-$, dividing by $k$ and letting $k\to\infty$, then using
additivity on the sum, gives
\[
 \zeta_\eta(F_+)+\zeta_\eta(F_-)
 =\zeta_\eta(|F|)
 =\max\{\zeta_\eta(F_+),\zeta_\eta(F_-)\}.
\]
Hence $\zeta_\eta(|F|)=0$.

Put $K=F^{-1}(0)$. For any $G\in C(M)$ and $\epsilon>0$,
compactness gives a constant $C>0$ such that
\[
 G\ge \min_K G-\epsilon-C|F|.
\]
By monotonicity, homogeneity and the shift by constants,
\[
 \zeta_\eta(G)\ge \min_K G-\epsilon.
\]
Letting $\epsilon$ tend to zero proves superheaviness.
For the original $F$, applying both superheavy bounds to $f(F)$, constant on $F^{-1}(t)$, gives~\eqref{eq:evaluate}.
\end{proof}

\begin{corollary}\label{c:joint-fiber}
Let $\Phi=(F_1,\ldots,F_k):M\to\R^k$ be a uniform limit of
smooth maps with pairwise Poisson commuting components. Then
\[
    \Phi^{-1}\bigl(\zeta_\eta(F_1),\ldots,\zeta_\eta(F_k)\bigr)
\]
is $\zeta_\eta$-superheavy.
\end{corollary}
\begin{proof}
Put $a_i=\zeta_\eta(F_i)$ and $D=\sum_{i=1}^k(F_i-a_i)^2$.
Applying Poisson additivity and~\eqref{eq:evaluate} to the
smooth approximations and passing to the uniform limit gives
\[
    \zeta_\eta(D)=\sum_{i=1}^k\bigl(\zeta_\eta(F_i)-a_i\bigr)^2=0.
\]
Since $D\ge0$, monotonicity gives $\min_M D=0$.
Then we apply Lemma~\ref{l:fiber}.
\end{proof}

\begin{proof}[Proof of Theorem~\ref{t:main}]
By \cite[Propositions~3.1.1 and~3.2.1]{KS}, the real
projective space $\R P^n$ is $\zeta_{n/(n+1)}$-superheavy,
and there exists a $\zeta_0$-superheavy Chekanov-type torus
$T_{\mathrm{Chek}}^n$ disjoint from $\R P^n$.
Choose a smooth function $F:M\to[0,1]$ such that
\[
F|_{\R P^n}=0,\qquad F|_{T_{\mathrm{Chek}}^n}=1.
\]
By superheaviness, we have
\[
\zeta_{n/(n+1)}(F)=0,\qquad \zeta_0(F)=1.
\]
By Lemma~\ref{l:weight-continuity}, for each $t\in[0,1]$ we can choose a weight
$\eta(t)$ with $\zeta_{\eta(t)}(F)=t$, taking $\eta(0)=n/(n+1)$ and
$\eta(1)=0$. No continuity of this choice is needed. Set $\sigma_t=\mu_{\eta(t)}$. This gives the prescribed
endpoints and proves part~(1).

For part~(2), Lemma~\ref{l:fiber} shows that every fiber $F^{-1}(t)$
is superheavy for the corresponding $\zeta_{\eta(t)}$. By
\eqref{eq:evaluate},
\[
              \sigma_t(\phi_{f(F)}^1)=\mean{f(F)}-f(t)
               \qquad (f\in C^\infty([0,1])) .
\]
For distinct $t_1,\ldots,t_m$ choose interpolation polynomials $p_j$
with $p_j(t_i)=\delta_{ij}$ and a nonzero nonnegative smooth bump $b$
supported away from the $t_i$. Since $F$ is onto, $\mean{b(F)}>0$.
Put
\[
 f_j=-p_j+\frac{\mean{p_j(F)}}{\mean{b(F)}}b,\qquad
 \Psi(v)=\phi_{\sum_j v_j f_j(F)}^1 .
\]
The Hamiltonians $f_j(F)$ Poisson commute and have zero mean.
Thus $\Psi$ is a homomorphism and $\sigma_{t_i}(\Psi(v))=v_i$.
Testing on coordinate vectors proves linear independence.
\end{proof}

\section{Superheavy fibers in Wu's degeneration}\label{s:outlook}
The polytope $\Delta\subset\R^2$ in Figure \ref{fig:wu} is given by
\[
x\ge 0, \quad y\ge 0, \quad x+4y\le 2.
\]
Consider the segment $x+2y=1$, $0\le x\le 1/3$.
Write
\[
 L_t=\Phi^{-1}\!\left(\frac{t}{3},\frac12-\frac{t}{6}\right),
 \qquad 0\le t\le1 .
\]
Thus $L_0=\R P^2$, and $L_t$ is a Lagrangian torus for $0<t\le1$.

\begin{proof}[Proof of Theorem~\ref{t:wu-support}]
Write $\Phi=(x,y)$ and let $v=(0,1/2)$. Choose a sequence of smooth cutoff functions
$0\le\chi_j\le1$ on $\Delta$ vanishing near $v$ and equal to
one outside a small ball $B_{1/j}(v)$. Since $\Phi$ is toric away from $\R P^2$,
the maps $v+(\chi_j\circ\Phi)(\Phi-v)$ are smooth with Poisson
commuting components and converge uniformly to $\Phi$.
By Corollary~\ref{c:joint-fiber}, the fiber over
$(x_\eta,y_\eta)=(\zeta_\eta(x),\zeta_\eta(y))$ is
$\zeta_\eta$-superheavy.

By Lemma~\ref{l:weight-continuity} and the uniform Lipschitz
bound for $\zeta_\eta$, the map $\eta\mapsto y_\eta$ is continuous.
By \cite[Proposition~3.1.1]{KS},
superheaviness of the endpoint fibers gives
$y_{2/3}=1/2$ and $y_0=1/3$. By continuity, the image of $\eta\mapsto y_\eta$ contains
the interval $[1/3,1/2]$. Hence, for every $t\in[0,1]$, we
may choose $\eta(t)$ with $y_{\eta(t)}=1/2-t/6$, taking $\eta(0)=2/3$
and $\eta(1)=0$. We remark that $\eta(t)$ may not be continuous in $t$, this is a pointwise choice.

It is known that on each horizontal slice where $y$ is constant, a probe method displaces every fiber except
possibly the midpoint fiber, as in
\cite[proof of Proposition~3.4]{TVi}. At $y=1/2$ the slice
is a single point. Hence $x_{\eta(t)}$ must satisfy that
\[
    x_{\eta(t)}=1-2y_{\eta(t)}=t/3,
\]
so that $L_t$ becomes $\zeta_{\eta(t)}$-superheavy.

Recall that in the proof of
Theorem~\ref{t:main} there is a choice $\sigma_t$. Now we set $\sigma_t=\mu_{\eta(t)}$ using above functions. The same arguments in Theorem \ref{t:main} continue to work. Then the estimate in Theorem \ref{t:wu-support} follows from the $\zeta_{\eta(t)}$-superheaviness of $L_t$.
\end{proof}

After a coordinate change, Wu's model in Figure \ref{fig:wu} matches with the model in \cite[Figure 8]{TVi}. Theorem~\ref{t:wu-support} will prove the asserted nondisplaceability in \cite[Conjecture~1.1]{TVi}. We leave the details for interested readers.

\bibliography{references}
\bibliographystyle{amsplain}

\end{document}